\documentclass{ifacconf}
\usepackage{amsmath}
\usepackage{amssymb}
\usepackage{graphicx}      
\usepackage{natbib}        
\usepackage{subcaption}
\usepackage{float}
\def\mat#1{\underline{\underline{#1}}}

\begin{document}
\begin{frontmatter}

\title{Efficient approximation of fractional integrals via Chebyshev approximation of the kernel with exponential sums} 

\author[First]{Kai Diethelm} 
\author[First]{Afshin Farhadi} 
\author[First]{Fred A. Fuchs} 
\address[First]{FANG, Technical University of Applied Sciences Würzburg-Schweinfurt, Ignaz-Schön-Str. 11, 97421 Schweinfurt, Germany (Email: \{fredalbert.fuchs, kai.diethelm, afshin.farhadi\}@thws.de)}

\begin{abstract}                
This study investigates the approximation of the kernel of the Riemann-Liouville fractional integral operator using a direct approach based on sums of exponentials that is highly accurate in the Chebyshev norm. The results are compared to estabished methods and show a significant reduction in the number of summands in the exponential sum. We present several applications of this approximation, including a Finite Element analysis of viscoelastic materials under dynamic loading.
\end{abstract}
\begin{keyword}
Fractional Integrals, Diffusive Representation,  Kernel Approximation, Quadrature Formula, Numerical Approximation, Exponential Sum Approximation, Chebyshev Norm
\end{keyword}

\end{frontmatter}

\section{INTRODUCTION and PRELIMINARIES}

To construct mathematical models for materials with viscoelastic behaviour, \citet{Caputo1971} described different materials like silver, brass and aluminium, which have a time dependent behaviour. They found out that the description with integer derivatives shows satisfactory results for German Silver but not for other materials like normal silver and aluminium. To have a better modelling they introduced the fractional calculus for viscoelastic materials and showed that this description is superior to the integer derivative modelling. The linear, one dimensional case of those material equations reads
\begin{equation}\label{MatFode1}
a{\sigma}+b D^{\alpha}{\sigma} = c {\epsilon} + dD^{\alpha}{\epsilon}, \quad t \in [0,T],
\end{equation}
with the initial conditions ${\sigma}(0) = 0$ or ${\epsilon}(0) = 0$, depending on the problem to analyse. Here $\sigma$ and $\epsilon$ denote the stress and strain, respectively, and $D^{\alpha}$ is the Caputo-type differential operator (see below). The material parameters $a$, $b$, $c$, $d$ and $\alpha \in (0,1)$ complete the model and must be detected by experiments. The material is supposed to be stress and strain free at the beginning. Especially the creep behaviour for long time periods is a matter of interest. Therefore we need numerical methods which are accurate for long time calculations, typically simulating real processes that run for many years.
The integration of these models is of great importance when using the Finite Element Method (FEM) because the memory requirements could lead to problems when analysing structures in the limited fast memory. The goal is to reduce the number of evaluation points for the integration as much as possible to be able to do such an analysis. In other words, fast numerical methods are essential and this defines the direction of our development.

Together with the given initial conditions, eq.~(\ref{MatFode1}) can be seen an initial value problem for a fractional ordinary differential equation (FODE) of the general form
\begin{equation}\label{FODE1}
D^{\alpha}y(t) = f(t,y(t)), \quad t \in [0,T], \quad y(0) = y_{0},
\end{equation}
where $0<\alpha <1$, $T$ is a real positive number, and $D^{\alpha}$ denotes the Caputo-type differential operator \cite[Chapter 3]{Diethelm2010} of order $\alpha$, which is defined by
\begin{equation}\label{FODE2}
D^{\alpha}y(t) := I^{1-\alpha} y'(t).
\end{equation}
Here, $I^{1-\alpha}$ represents the Riemann-Liouville (RL) fractional integral operator of order $1-\alpha$ and starting point $0$ defined by 
\begin{equation}\label{RLIntegral}
	I^{\alpha} f(t) = \frac{1}{\Gamma(\alpha)}\int_0^t(t-\tau)^{\alpha-1}f(\tau) \, \mathrm d\tau.
\end{equation}
The fractional integral can be seen as a Laplace-type convolution of the integrand $f$ with the kernel function
\begin{equation}\label{ConvolutionKernel}
      K(t) = t^{\alpha-1}.
\end{equation}

Here we look at two different efficient approaches to numerically handle this integral. The first one which we will call the \textit{indirect} or integral approach approximates the power function of the convolution kernel by its integral description
\begin{equation}\label{PowerInt}
t^{\alpha-1} = \frac{\mathcal{L}[(\cdot)^{-\alpha}](t) }{\Gamma(1-\alpha)}  = \frac{1}{\Gamma(1-\alpha)} \int_{0}^{\infty}\mathrm e^{-pt}p^{-\alpha}\, \mathrm dp,
\end{equation} 
where $\Gamma$ denotes Euler's Gamma function.
This means that the kernel function $t^{\alpha-1}$ of the RL integral operator is (up to a multiplicative constant) the Laplace transform of $p^{-\alpha}$. One now can use different substitutions for $p$ in the integral to influence the behaviour of the integrand to evalute it most cost effectively. Depending on the substitution of $p$, different quadrature formulas can be applied, e.g.\ a variant of Gaussian integration or the more easier to use trapezoidal rule if the integrand decays rapidly. 
Examples for such substitutions are $p=\mathrm e^{x}$ or $p=\exp(x-\mathrm e^{-x})$.

There is a couple of papers going this first way. For instance, \cite{Li2010Fast} computed the fractional integral by employing an integral representation of the convolution kernel. Subsequently, she devised an efficient quadrature method for this integral representation and incorporated it into a fast time-stepping technique. The underlying quadrature method is a compound Gaussian integration in dyadic intervals, which is independent of time but has a big number $(>100)$ of integration points to evaluate the power function approximation. One important aspect is that the integration in time starts with a small distance $\delta > 0$ from the singular point. The stepsize should in the beginning be greater than $\delta$.

\citet{beylkin2005approximation} introduced an algorithmic framework for approximating integrals with Gaussian kernels on a finite interval by a short sum of exponentials. Their method produces, for any prescribed accuracy, a representation with far fewer terms than the standard Fourier representations would require. 
In another study \citep{beylkin2010approximation}, they applied the integral representation of the power function $t^{-\beta}$, $\beta = 1-\alpha > 0$, enabling them to approximate it using exponential functions. This approach allows a more efficient computation. Also a Prony method was applied to reduce the number of terms in the exponential sum. The Prony methods seems to be very fruitful and was further investigated by \citet{Chaudhary2025}.

Building on the former exponential sum approach by \citet{beylkin2010approximation}, \citet{mclean2018exponential} revisited the approximation of the power function $t^{-\beta}$, $\beta > 0$. Using the substitutions $p=\mathrm e^{x}$ or $p=\exp (x-\mathrm e^{-x})$, he obtains an approximation for $t^{-\beta}$. After applying the trapezoidal rule, an exponential sum approximation is derived. A reduction of the number of terms in the exponential sums by Prony's method is also discussed.

\citet{diethelm2023diffusive} uses a more general substitution $p = \psi(r)$ and defines a so-called \textit{admissible transformation} $\psi$. With the help of Fubini's theorem, he derives the so-called \textit{diffusive representation} for the fractional integral, which can be computed numerically by different quadrature rules. We will review the most important steps to understand the idea of the diffusive representation:

\begin{defn}
A function $\psi: \Omega \rightarrow (0,\infty)$ is called an \emph{admissible transformation} if it satisfies the following criteria:
\begin{description}
  \item[(i)] The domain $\Omega$ is a non-empty open interval.
  \item[(ii)] $\psi$ is strictly monotonically increasing.
  \item[(iii)] $\psi\in C^1(\Omega)$.
  \item[(iv)] $\lim_{r\rightarrow \inf \Omega}\psi(r)=0$ and $\lim_{r\rightarrow \sup \Omega}\psi(r)=+\infty$.
\end{description}
\end{defn}

\begin{thm}
For a given admissible transformation  $\psi$, the Riemann-Liouville integral of order $\alpha>0$, $\alpha \notin \mathbb{N}$, for a function $f\in C[0,b]$ with $b \in (0, \infty)$ can be expressed as
\begin{equation}\label{RLDiffusiveIntegral}
I^{\alpha} f(t)=\int_{\Omega}\phi(t,r) \, \mathrm dr
\end{equation}
with
\begin{equation}
\begin{array}{ll}
\phi(t,r)=c_{\alpha}&\psi^{\prime}(r)(\psi(r))^{n-\alpha-1}\\
&\times\int_0^t (t-\tau)^{n-1} \mathrm e^{-(t-\tau)\psi(r)} f(\tau) \, \mathrm d\tau,\label{phi}
\end{array}
\end{equation}
where $n=\lceil\alpha\rceil$ and the constant $c_{\alpha}$ is given by 
\begin{equation*}
c_{\alpha}=\frac{\sin\pi \alpha}{\pi}\cdot \prod_{l=1}^{n-1}\frac{1}{l-\alpha}.
\end{equation*}
Moreover, when considering a fixed value of $r \in \Omega$, the function $\phi(\cdot, r)$ is distinguished as the unique solution to the $n$-th order differential equation
\begin{equation}\label{DE}
\begin{array}{ll}
\sum_{k=0}^n \binom{n}{k} &(\psi(r))^{n-k}\frac{\partial^k \phi(t,r)}{\partial t^k}\\
&=c_{\alpha}\psi^{\prime}(r)(\psi(r))^{n-\alpha-1}(n-1)! \cdot f(t)
\end{array}
\end{equation}
for $t \in [0,b]$, subject to the initial conditions
\begin{equation}
\frac{\partial^k \phi(0,r)}{\partial t^k}=0.
\end{equation}
\end{thm}

\begin{defn}
The representation (\ref{RLDiffusiveIntegral}) of the Riemann-Liouville integral is called a \emph{diffusive representation} of $I_a^\alpha f$.
\end{defn}

The admissible function $\psi$ should be selected according to the required approximation accuray. Also the quadrature rules have to be choosen carefully. To be on the safe side one has to investigate the behaviour at the limit bounds for $\phi(t,r)$ in $\Omega$.
\begin{exmp}\label{example2}
The function defined for $r \in \Omega = (-\infty,\infty)$ by
\begin{equation}\label{ex2}
 \psi(r)= \exp(r-\mathrm e^{-r}),
\end{equation}
behaves as
\begin{equation}\label{asymp 31}
 |\phi(t,r)|\leq C (1+\mathrm e^{-r})\mathrm e^{-\alpha (r-\mathrm e^{-r})} \quad \text{as}\,\,\, r \rightarrow \infty
\end{equation}
and 
\begin{equation}\label{asymp 41}
 |\phi(t,r)|\leq C(1+\mathrm e^{-r})\mathrm e^{(1-\alpha) (r-\mathrm e^{-r})} \quad \text{as}\,\,r\rightarrow -\infty.
\end{equation}
Here we can identify two different types of decay behaviour. The first is a Freud (exponential) and the second Erdös (hyperexponential) decay \citep{levin2001orthogonal}. This is important when it comes to numerical integration of both parts for our $\psi$ functions in the examples:
\begin{equation}
I^{\alpha}f(t)=\int_{-\infty}^{\infty}\phi(t,r) \, \mathrm dr = J_1 + J_2
\end{equation} 
where $J_1$ and $J_2$ denote the integration over the intervals $(-\infty,0]$ and $[0,\infty)$, respectivly.
The suggestion is to adjust the numerical method to take care of the different decay behaviour in the different intervals of integration \citep{Gautschi2020}. This is currently under investigation and will be presented in a separate paper.
\end{exmp}

The focus of the current paper is the substitution of the power function in the RL integral (\ref{RLIntegral}) with a fractional order $\alpha$ for the interval $(\delta,T)$ by an exponential sum approximation with a sufficient number of exponential summands to fulfill our accuracy requirements. This exponential sum approximation is not derived by an integral like \eqref{PowerInt}, so we call it a \textit{direct} approximation approach for the power function $t^{\alpha-1}$. It is based on the work of \cite{ BraessHackbusch2005} (see also \cite{Hackbusch2019})  and is a best approximation of the power function by sums of exponentials over a closed interval $[\delta, b]$ with $0 < \delta < b \leq \infty$. This approximation has been used in numerous applications, but we have not seen it in the context of substituting the power kernel of a fractional integral yet. Here we adapt and expand this method to develop an optimal finite exponential sum approximation for the kernel of the RL fractional integral $I^\alpha$ in the form
\begin{equation}\label{ExponentialSUM}
t^{\alpha-1}\approx s_N(t)=\sum_{l=1}^{N} w_l \mathrm e^{-\beta_lt}\quad \text{ for }\,\,t\in [\delta,b].
\end{equation}
where $N>0$ denotes the number of approximation points.  

For a fixed interval, it is known that the best approximation of the form (\ref{ExponentialSUM}) with respect to the Chebyshev norm, 
i.e.\ the choice of $w_l$ and $\beta_l$ that minimizes the error
\[
	 \| (\cdot)^{\alpha-1} - s_N\|_{\infty} := \max \{ |t^{\alpha-1} - s_N(t)| : a \leq t \leq b  \},
\]
is uniquely determined.
This approximation has the advantage to have a limited maximum error also when it is used on the unbounded interval $(1, \infty)$ \citep{Hackbusch2019}. This error depends on the number of approximation coefficients and also on $\alpha$.

\section{The Indirect or Integral Approach to Evaluate the Power Function}

In this section, we discuss some promising variants of the diffusive representation (\ref{RLDiffusiveIntegral}) of the fractional integral of order $\alpha\in (0,1)$. We illustrate that within this representation, the integrand $\phi(t,r)$ demonstrates an exponential decay as the variable $r$ approaches the boundary points of the integration domain. This property, combined with the smoothness property, facilitates efficient numerical integration. We will show some examples and the decay behaviour.

Based on these observations, we then proceed to derive an exponential sum approximation for the kernel function of the integral presented in (\ref{RLIntegral}). To this end, we employ the trapezoidal rule to discretize the integral over an unbounded domain. This rule offers an explicit discretization of the integral over the unbounded domain, expressed as a sum of exponential terms. Importantly, our integrand defined in (\ref{PowerInt}) exhibits a vital property of exponential decay as outlined already. This characteristic allows for the effective utilization of the well-established trapezoidal rule, known for its accuracy in such scenarios. For a more in-depth understanding of the exponential sum approximation, interested readers can refer to the work presented by \cite{beylkin2010approximation} and \cite{mclean2018exponential}. 
We recall that it is possible to express the value of $I^{\alpha}f(t)$ in the form
\begin{equation*}
I^{\alpha}f(t)=c_{\alpha}\int_0^t\int_{0}^{\infty}\bigg(\frac{p}{t-\tau}\bigg)^{(1-\alpha)} \mathrm e^{-p}p^{-1}f(\tau) \, \mathrm dp \, \mathrm d\tau,
\end{equation*}
see, e.g., \citet[proof of Theorem 1]{diethelm2023diffusive} by a substitution of the kernel by the integral representation of $t^{\alpha-1}$ by \eqref{PowerInt}.
The substitution $p= (t - \tau) \psi(r)=(t-\tau) \exp (r-\mathrm e^{-r})$ leads to
\begin{align*}\label{integralpart2}
I^{\alpha}f(t)= {} &c_{\alpha}\int_0^t\int_{-\infty}^{\infty}(1+\mathrm e^{-r})[\exp(r-\mathrm e^{-r})]^{(1-\alpha)}\nonumber\\
&\quad\times\exp[-(t-\tau)\exp(r-\mathrm e^{-r})]f(\tau) \, \mathrm dr \, \mathrm d\tau
\end{align*}
which can be expressed as
\begin{align*}
I^{\alpha}_af(t)=c_{\alpha}\int_a^tK(t-\tau)f(\tau) \, \mathrm d\tau
\end{align*}
where the kernel $K(t)$ is given by
\begin{eqnarray}\label{Kerneldiff2}
K(t)=&\int_{-\infty}^{\infty}(1+\mathrm e^{-r})[\exp(r-\mathrm e^{-r})]^{(1-\alpha)}\nonumber\\
&\quad\times\exp[-t\exp(r-\mathrm e^{-r})] \, \mathrm dr.
\end{eqnarray}
Applying the trapezoidal rule to discretize the integral with step size $h>0$, we obtain 
\begin{equation}
\begin{array}{ll}
K(t)&\approx \,h\sum_{l=-\infty}^{\infty}(1+\mathrm e^{-lh})[\exp(l h-\mathrm e^{-l h})]^{(1-\alpha)}\nonumber\\
&\quad\quad\quad\quad\times\exp[-t\exp(l h-\mathrm e^{-l h})]\nonumber\\
&=\sum_{l=-\infty}^{\infty} w_l \mathrm e^{-\beta_l t}\label{6}
\end{array}
\end{equation}
with
\begin{align*}
w_l = h(1+\mathrm e^{-lh})[\exp(lh-\mathrm e^{-lh})]^{(1-\alpha)}
\end{align*}
and 
\begin{align*}
\beta_l=\exp(lh-\mathrm e^{-lh}).
\end{align*}
If we limit $t$ to a closed interval $[\delta, b-a]$ with $0 < \delta < b-a < \infty$, we can expand and adapt this method to develop a finite exponential sum approximation for the kernel $K$ given by
\begin{eqnarray}\label{finitesumappr1}
K(t)\approx\sum_{l=-M}^{N} w_l \mathrm e^{-\beta_lt}\quad \text{ for }\,\,t\in [\delta,b-a]
\end{eqnarray}
for suitable choices of $M>0$ and $N>0$.

\section{Direct Approach by Exponential Sum Approximation in the Chebyshev Norm }

In the following subsections we will describe how to use the direct exponential sum approximation. The main motivation for this approach is the article by \citet{Hackbusch2019} and we will use the notation from that reference. In that paper the approximation is presented for $t^{-1}$. Since we need to approximate $t^{-\beta}$, our goal is to find an exponential sum approximation in the form
\begin{equation}\label{ExpFuncApp}
E_k(t) = \sum_{l=1}^{k} a_l \exp (-b_l t)  \approx t^{-\beta}
\end{equation}
to approximate our kernel for different $\beta$, which is similar to the one we used already for the indirect approach for our special kernel function. 

The main novelty in our approach is that we want to find the coefficients for a fixed $k$ that minimize the error of our approximation as good as possible.
First of all we have to look at the special properties this approximation offers.

\subsection{Properties}

From the definition mentioned in the introduction, it follows that the minimum error can be written as
\begin{align}
 \nonumber 
\epsilon_{[A, B]}(k) & = \min_{a_1, a_2, \ldots, a_k, b_1, b_2, \ldots, b_k} \|(\cdot)^{-\beta} - E_k\|_{\infty,[A, B]} \\
	& = \|(\cdot)^{-\beta} - E^{*}_k\|_{\infty,[A, B]} \label{ExpFuncAppalfaErr}
\end{align}
where $E^{*}_k$ denotes the best approximation of the form \eqref{ExpFuncApp} with respect to the Chebyshev norm on the interval $[A, B]$.
The resulting coefficients depend on the underlying interval $[A, B]$.
By using the map $[A, B] \ni t \mapsto t ':= t/A \in  [1, R]$ with $R = B/A$, one is able to determine the optimal values for the interval $[A, B]$ from those for $[1, R]$ by the relation 
\begin{equation}
a_{l,[A,B]} = A^{-\beta} a_{l,[1,R]} , \quad b_{l,[A,B]} = A^{-1} b_{l,[1,R]}
\end{equation}
with the associated optimal error 
\begin{equation}
\epsilon_{[A,B]}(k):= A^{-\beta} \epsilon_{[1,R]}(k).
\end{equation}
For $\beta = 1$, \citet{Hackbusch2019} computes all coefficients $a_l$ and $b_l$ for many different values of $k$, notices that all these coefficients are positive, so that the numerical evaluation of the sum is stable, and presents some bounds for the error. Especially when $R = \infty$ the error is bounded by 
\begin{equation}\label{Errinfinity}
\epsilon_{[1, \infty]}(k)\leq 16 \mathrm e^{-\pi\sqrt{k}} \quad \mbox{ when } \beta = 1.
\end{equation}

\begin{figure}[htbp]
\centering
\begin{subfigure}[b]{0.24\textwidth}
    \includegraphics[width=\textwidth]{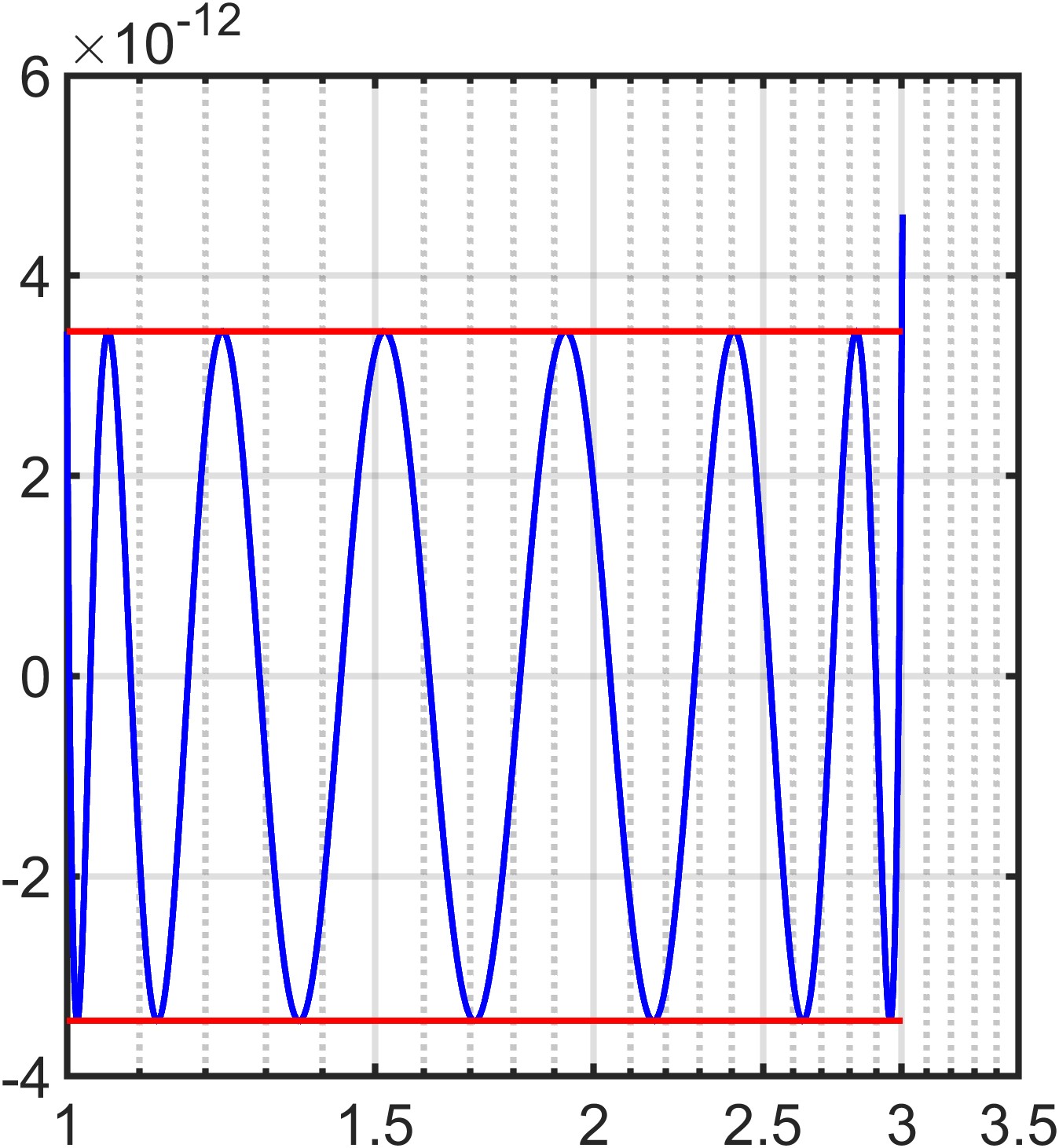}
    \caption{$\beta=1$ and $k = 7$}
    \label{subfig1a}
\end{subfigure}
\begin{subfigure}[b]{0.24\textwidth}
    \includegraphics[width=\textwidth]{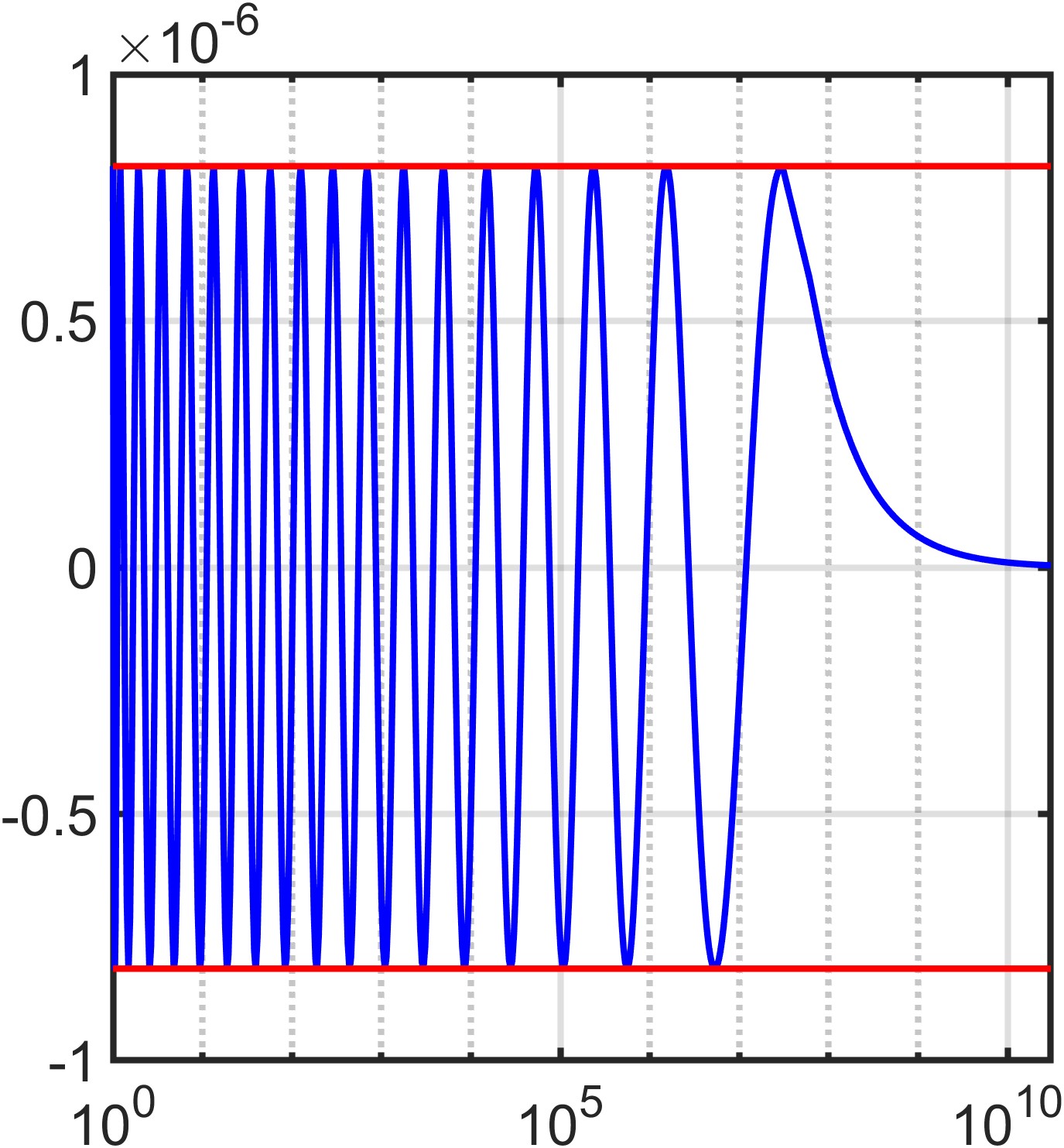}
    \caption{$\beta=0.8$ and $k = 17$}
    \label{subfig1b}
\end{subfigure}
\hfill
\caption{Equioscillation behaviour of the approximation error for different values of $\beta$ in the intervall $[1,R]$.}
\end{figure}

We now consider the behaviour of the approximation error $\epsilon_{[1, R]}(k)$ for varying $R$. For example, Figure \ref{subfig1a} shows that in the case of $\beta = 1$ with $R = 3$, the error has a positive slope at the last extremum, which occurs at $R$. As we see here  for values  greater than $R = 3$, the error increases. However, by increasing $R$ and calculating new coefficients, for some certain $R=R_{k}^{*}$, the slope at the last extremum is equal to $0$ such that for $R > R_{k}^{*}$ the error decreases as shown in Figure  \ref{subfig1b} for $\beta=0.8$. Here, the value of $R_{k}^{*}$ approximately equals $3.0434E+07$.

The detection of the optimal coefficients is a highly nonlinear optimization problem and hence not an easy task. \citet{Hackbusch2019} uses a Remez algorithm in combination with a trial-and-error approach
for $\beta=1$ and $\beta=0.5$. The coefficients are tabulated and published on the website mentioned in the reference.

\subsection{Application to the RL integral kernel function}

\begin{figure}[t]
    \centering
    \begin{subfigure}[t]{0.48\linewidth}
        \centering
        \includegraphics[width=\linewidth]{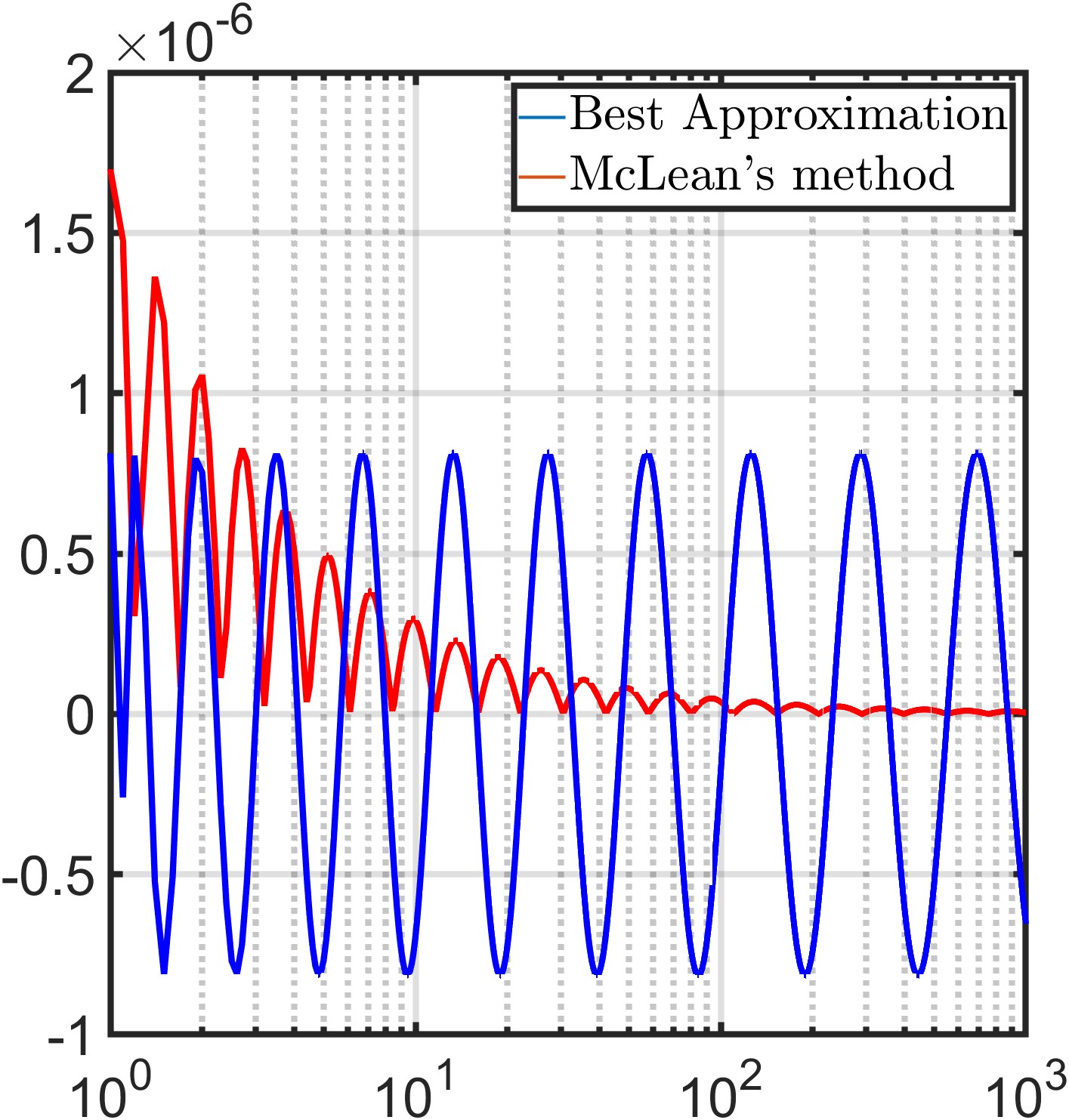}
        \caption{Errors for $\alpha=0.2$ when the sum of exponentials contains 41 summands for McLean's method
   	and 17 summands for the method based on the best approximation.}
        \label{subfig2a}
    \end{subfigure}\hfill
    \begin{subfigure}[t]{0.48\linewidth}
        \centering
        \includegraphics[width=\linewidth]{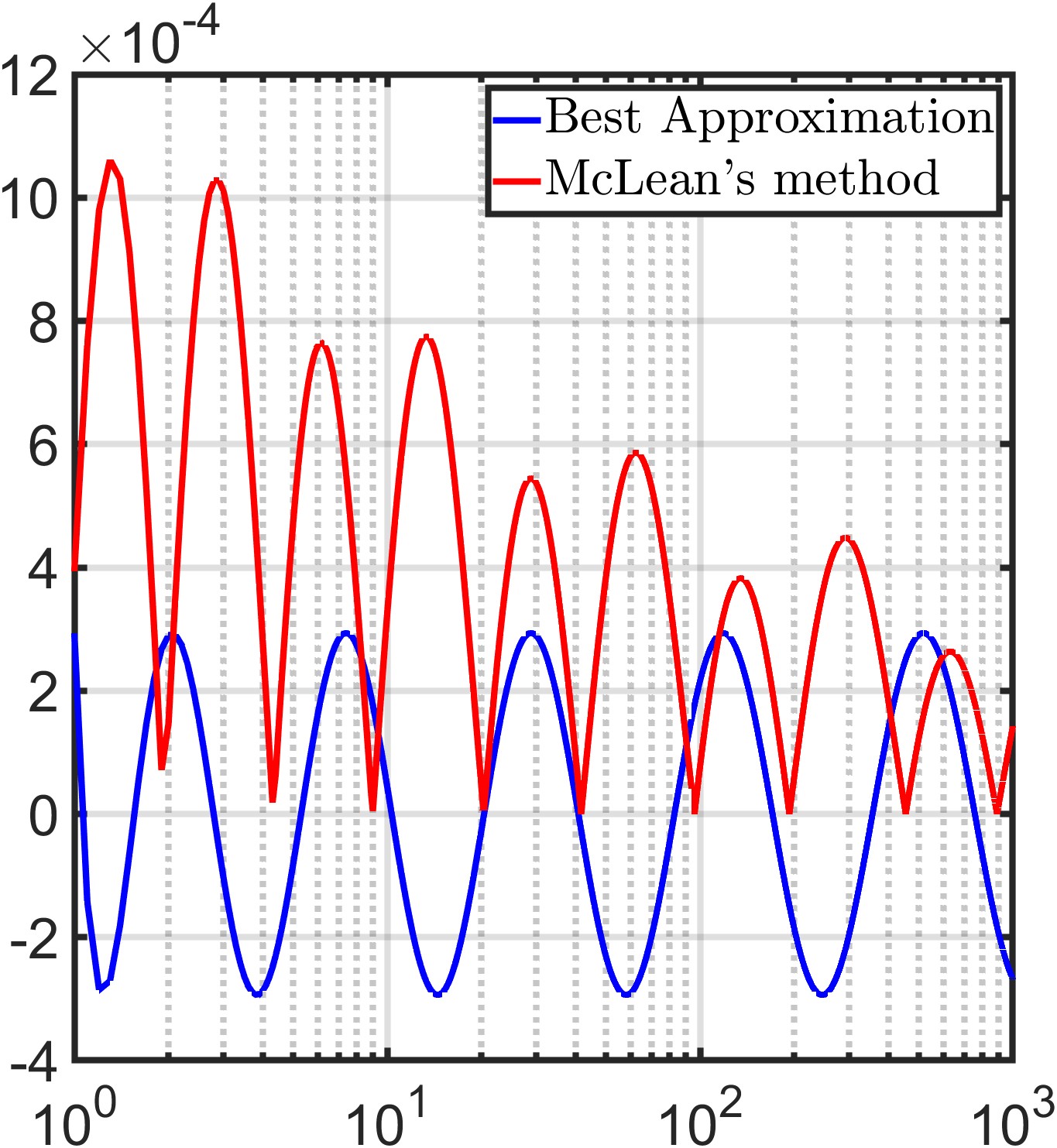}
        \caption{Errors for $\alpha=0.8$ when the sum of exponentials contains 34 summands for McLean's method
   	and 17 summands for the method based on the best approximation.}
        \label{subfig2b}
    \end{subfigure}
    \caption{Comparison of the approximation error for the function $t^{\alpha-1}$ with McLean's method and with the method based on  the best approximation.}
    \label{fig:FigCompare}
\end{figure}

A finite exponential sum approximation for the kernel function in the fractional integral (\ref{RLIntegral}) is obtained as
\begin{equation}\label{TrapExpFin}
 	t^{\alpha-1} \approx f(t,\theta) := \frac{1}{\Gamma(1-\alpha)}\sum_{l=1}^{k} w_{l}\mathrm e^{b_{l}t} \quad \text{for} \quad t \in [\delta,T],
\end{equation}
where $0 < \delta < T$, $ \theta = (w_1, \dots, w_k, b_1, \dots, b_k) \in \mathbb{R}^{2k}$ is the vector of parameters $w_l$ and $b_{l}$ for $\beta = 1-\alpha$ and the corresponding called the weights and exponents, respectively, and
the computational cost (i.e.\ the number $k$ of terms in the sum of exponentials) is specified and limited reaching an approximation error of choice.  The result is a compact exponential sum representation of the power-law kernel. If one changes the value of $\alpha$ then the algorithm has to be started again to get the new coefficients. This is a time consuming procedure because the problem is nonlinear and a lot of tricks are needed to achieve convergence of the iterative solver \citep{Hackbusch2019}. Another drawback is the slow convergence when $\alpha$ is close to $0$. Nevertheless it make sense to approximate the power function by a sum of exponentials, because it is an efficient method in terms of evaluation points, and if we have found the coefficients for our needed accuracy, the function can be evaluated for the whole interval. Figure \ref{fig:FigCompare} shows the comparison of the absolute error for two different $\alpha$ values with McLean's indirect method and the direct method based on the best approximation for the approximation of the power function by exponential sums.

\section{Numerical Algorithm for the Evaluation of the RL Integral and Applications}

In this section we will present the algorithm to solve FODEs with both approach types (indirect and direct) and apply them to a well known use case.

\subsection{Numerical Algorithm for Approximating Fractional Integral using Exponential Sum Approximation of the Kernel Function}
For the numerical computation of $I^{\alpha}f(t)$ at the points of the grid $a=t_0<t_1<\cdots <t_{P}=b$, let $F^n = f(t_n)$ and define a piecewise constant interpolant $\tilde{F}(t)=F^n$ for $t\in J_n=(t_{n-1},t_n)$. Then, following \citet{mclean2018exponential}, we write
\begin{equation}
  I^{\alpha}f(t_n) =c_{\alpha}\int_0^{t_n}K(t_n-\tau)f(\tau) \, \mathrm d\tau \approx \sum_{j=1}^{n}z_{nj}F^j
\end{equation}
where 
\begin{equation}
z_{nj}=c_{\alpha}\int_{J_j}K(t_n-\tau) \, \mathrm d\tau.
\end{equation}
The computational complexity for calculating this sum within the range of $1\leq n\leq P$ in a conventional way scales proportionally to $P^2$. Such quadratic growth can pose challenges, particularly in scenarios where each $F^j$ represents a large vector rather than a scalar. Furthermore, storing $F^j$ in active memory for all time levels $j$ may not be feasible. 
Here we define an efficient algorithm to avoid these challenges based on the exponential sum approximation to the kernel $K$ such as 
\begin{equation}
K(t)\approx \sum_{l=1}^{\Lambda}w_l \mathrm e^{\beta_l t} \quad \mbox{ for }\quad \delta\leq t\leq b, 
\end{equation} 
provided that the moderate number of terms $\Lambda$ can achieve adequate accuracy for a choice of $\delta>0$ that is smaller than the time step $\Delta t_n=t_n-t_{n-1}$ for all $n$. Certainly, if $\Delta t_n\geq \delta$ then $\delta\leq t_n-\tau \leq b$ for $0\leq \tau \leq t_{n-1}$, and therefore
\begin{eqnarray*}
\sum_{j=1}^{n-1}z_{nj}F^j &=&c_{\alpha}\int_{0}^{t_{n-1}}K(t_n-\tau)\tilde{F}(\tau) \, \mathrm d\tau\\
&=& \sum_{l=1}^{\Lambda} \Phi_l^n
\end{eqnarray*}
where 
\begin{equation*}
\Phi_l^n  =  c_{\alpha}w_l \int_{0}^{t_{n-1}}\mathrm e^{\beta_l (t_n-\tau)}\tilde{F}(\tau) \, \mathrm d\tau
 	=   \sum_{j=1}^{n-1}K_{lnj}F^j
\end{equation*}
and 
\begin{equation}
K_{lnj}= c_{\alpha}w_l\int_{J_j}\mathrm e^{\beta_l (t_n-\tau)} \, \mathrm d\tau.
\end{equation}
Hence the approximation for the integral is expressed as
\begin{equation}\label{Trapappro1}
I^{\alpha}\tilde{F}(t_n)\approx z_{nn}F^n+ \sum_{l=1}^{\Lambda} \Phi_l^n
\end{equation}
and evaluated utilizing the recursion formula
\begin{equation}\label{Trapappro2}
\Phi_l^n=K_{l,n,n-1}F^{n-1}+\mathrm e^{\beta l \Delta t_n}\Phi_l^{n-1} \qquad (2\leq n \leq P)
\end{equation}
with starting value $\Phi_l^1=0$.
Thus we can efficiently compute $I^{\alpha}\tilde{F}(t_n)$ with a satisfactory level of accuracy using a number of operations that is proportional to $\Lambda \cdot P$. This approach yields substantial computational savings, particularly when $\Lambda \ll P$. Moreover, we have the flexibility to overwrite $\Phi_l^{n-1}$ with $\Phi_l^{n}$, and $F^{n-1}$ with $F^{n}$, effectively reducing the active storage requirement from being proportional to $P$ to being proportional to $\Lambda$. This algorithm can be easily integrated in a code for solving FODE for linear and nonlinear cases. The latter needs the implementation of an internal iterative solver (e.g.\ a Newton method) to compute the approximate solution at time $t_n$.

\subsection{Numerical Example}
\begin{figure}[htbp]
\begin{subfigure}[b]{0.23\textwidth}
    \includegraphics[width=\textwidth]{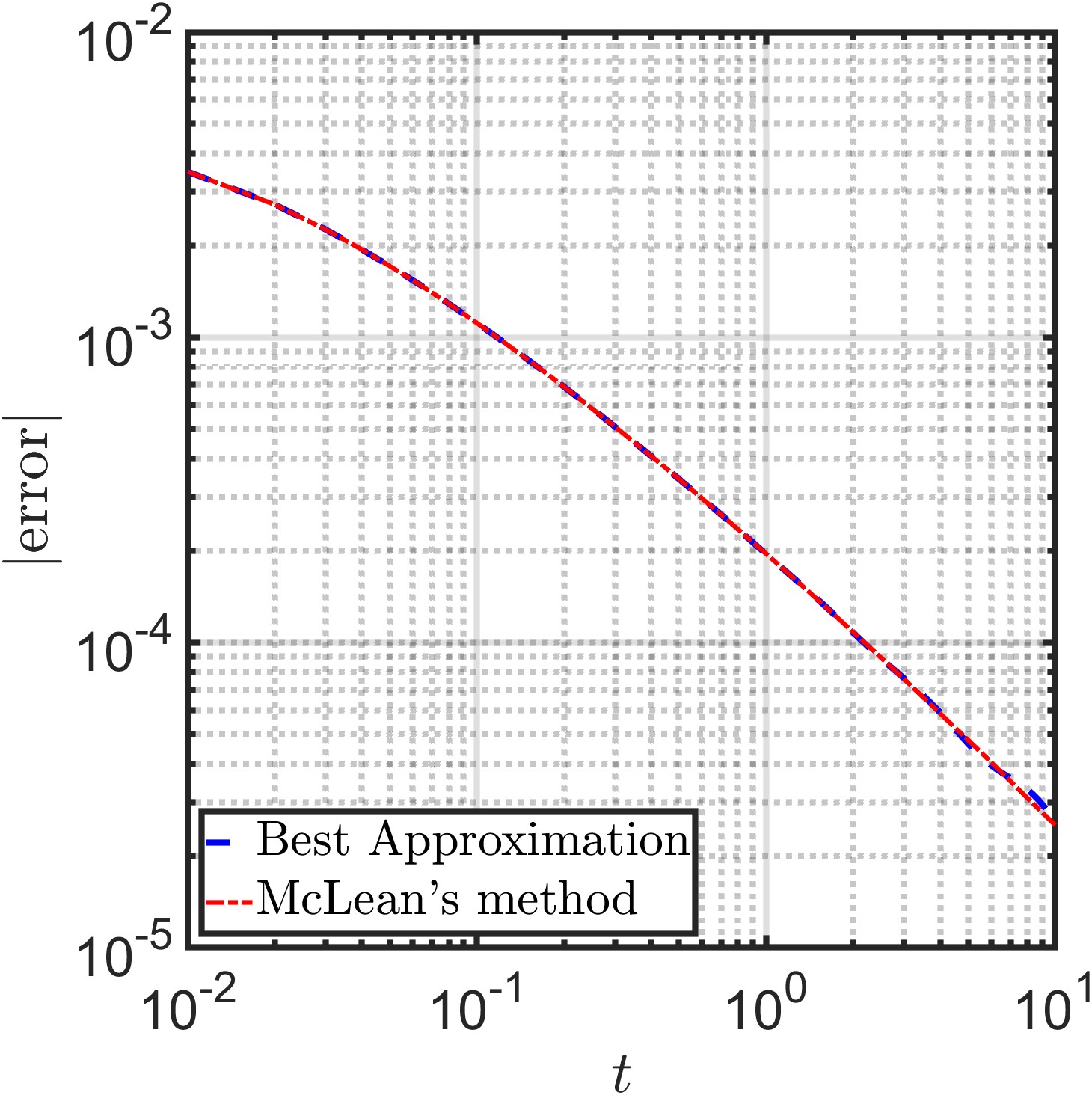}
   \caption{Errors for $\alpha=0.2$ when the sum of exponentials contains 41 summands for McLean's method
   	and 17 summands for the method based on the best approximation.}
    \label{subfig:7-a}
\end{subfigure}
\hfill
\begin{subfigure}[b]{0.23\textwidth}
    \includegraphics[width=\textwidth]{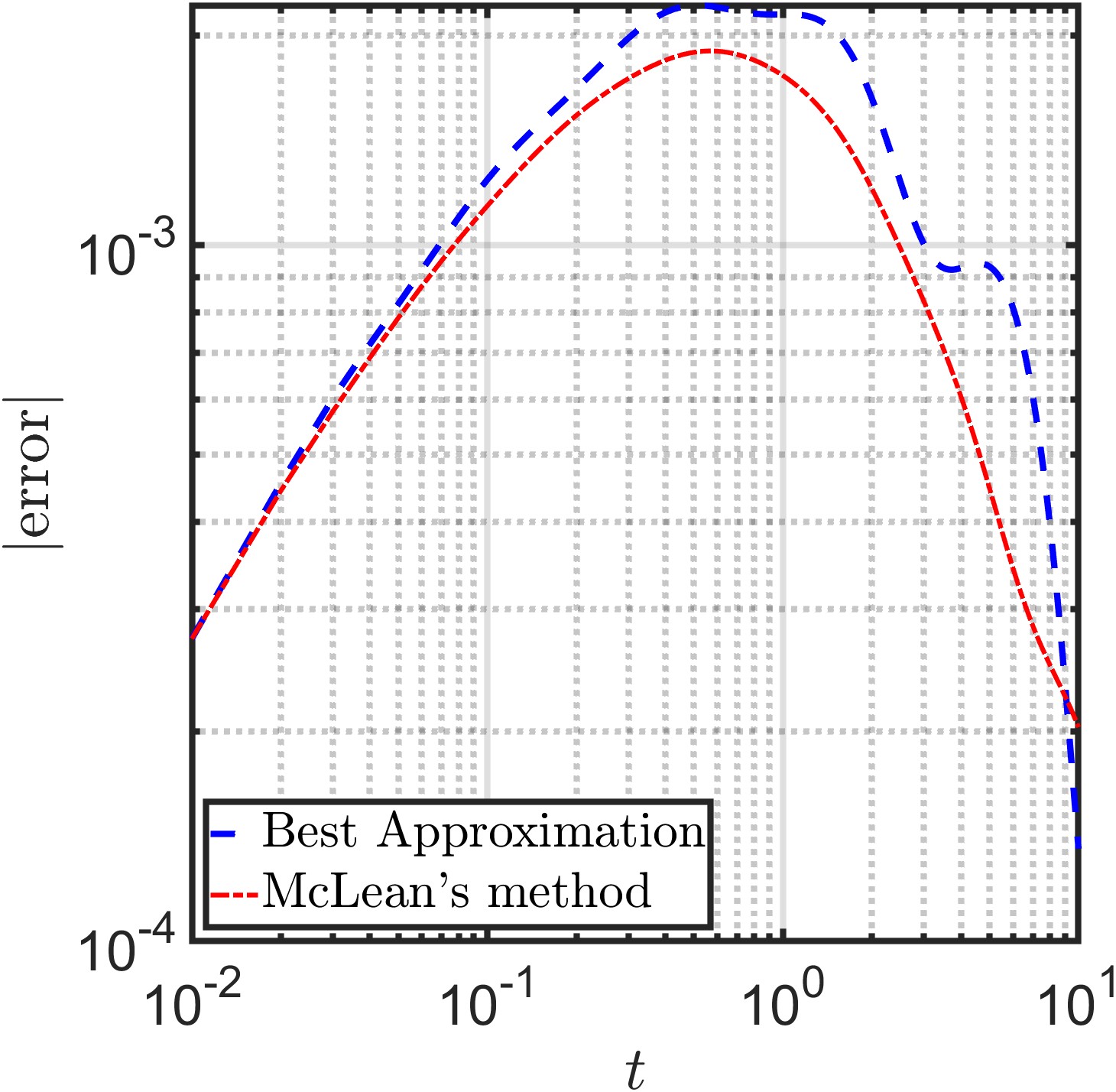}
    \caption{Errors for $\alpha=0.8$ when the sum of exponentials contains 64 summands for McLean's method
   	and 17 summands for the method based on the best approximation.}
    \label{subfig:7-b}
\end{subfigure}
\caption{Absolute approximation errors for numerical solution of problem \eqref{FODEML} with McLean's method and with the methd based on the best approximation.}
\label{Fig3}
\end{figure}

In this section we present the results for the well known FODE as a first test example to compare the different investigated methods, namely
\begin{equation}\label{FODEML}
D^{\alpha}y(t) = -{\lambda}y(t), \quad t \in [0,T], \quad y(0) = 1,
\end{equation}
with the solution
\begin{equation}\label{FODEML1}
y(t) = E_{\alpha}(-{\lambda}t^{\alpha}), \quad t \in [0,T],
\end{equation}
where $E_{\alpha}$ is the one parameter Mittag-Leffler function. For test purposes we set $\lambda = 1$. The results are shown in Fig.\ \ref{Fig3} for a stepsize $h=0.01$ and $T=10$. 

The comparison shows that the approximation errors hardly differ between the two methods. There is, however, an important difference in the number of points which is significantly smaller when we use the best approximation. Fewer points means not only a shorter run time but also lower memory requirements. This is especially important for bigger calculations as they arise, e.g., in FEM simulations of complex structures. A simple example for such an application is presented in the next section.

\section{Dynamic FEM Calculation of an Oscillating Beam}

We give only a brief description of the FE method. To get a deeper understanding, the reader is referred to the book of \cite{Li2021} where it is also shown how to implement the method in MATLAB. The FEM is used to solve engineering problems not only in structural mechanics as we will discuss here. The ansatz for the displacements $u_i={(u_x,u_y,u_z)^T}$ is done by ansatz functions $H$ at the nodes of the element $E_i$,
\begin{equation}\label{FEMdispl}
\underline{u} = \mat{H}  \cdot \underline{\tilde u}
\end{equation}
The strain displacement matrix $\mat{B}$ is used to detect the strains. This matrix is derived by differentiation of the ansatz functions and $\underline{\tilde u}$ denotes the vector of coefficients at the nodes of the element. The connection between $\underline{\tilde u}$ and
the strain vector $\underline \epsilon$ is then given by
\begin{equation}\label{FEMstrain}
\underline{\epsilon} = \mat{B} \cdot \underline{\tilde u}.
\end{equation}
The dynamic equilibrium equations are derived from the Principle of Virtual Work. That means the internal forces are equal to the external forces, viz.\ 
\begin{equation}\label{FEMequi}
\underline{F_{\text{int}}} = \underline{F_{\text{ext}}} .
\end{equation}
The internal forces in a dynamical analysis are calculated in each element by
\begin{equation}\label{FEMdyna}
\underline{F_{\text{int}}} = \int_V\mat{B}^T\underline{\sigma} \mathrm dV + \mat{M} \cdot \underline{a} .
\end{equation}
Here $\underline{a}$ denotes the acceleration, i.e.\ the second derivative of $\underline{u}$ with respect to time, and $\mat{M}$ is the mass matrix. The first integral on the right-hand side of \eqref{FEMdyna} is known as the stiffness matrix. In our case the stiffness matrix depends on the velocity, i.e.\ the first time derivative of $\underline{u}$. On a global level all the elemental parts are assembled to get the overall matrices.

The internal forces are detected by the internal stresses $\underline \sigma$ and the inertia forces coming from the acceleration. This leads to an ODE system of second order in time. This system is integrated by the Newmark algorithm and leads to an in general nonlinear system of unknowns, which is solved by the Newton-Raphson algorithm. Normally a damping matrix $C$ that depends on the velocities is used to model the damping behaviour of the material or structure. In our case this is realized by the material model itself, so we do not use any kind of damping matrix.

\begin{figure}[htbp]
\centering
\begin{subfigure}[b]{0.4\textwidth}
    \includegraphics[width=\textwidth]{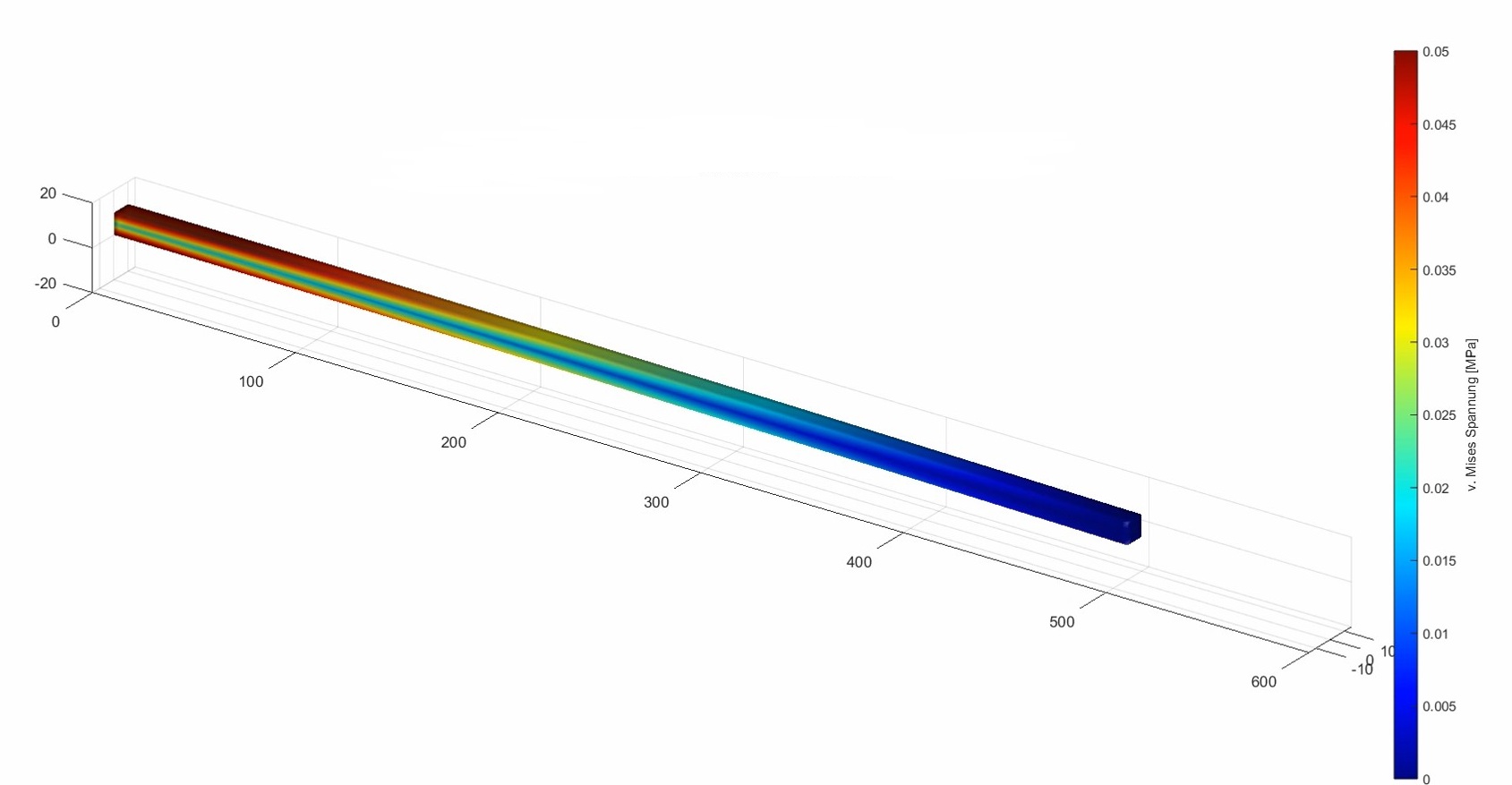}
    \caption{FEM model and equivalent stress during loading.}
    \label{subfig:3-a}
\end{subfigure}
\begin{subfigure}[b]{0.4\textwidth}
    \includegraphics[width=\textwidth]{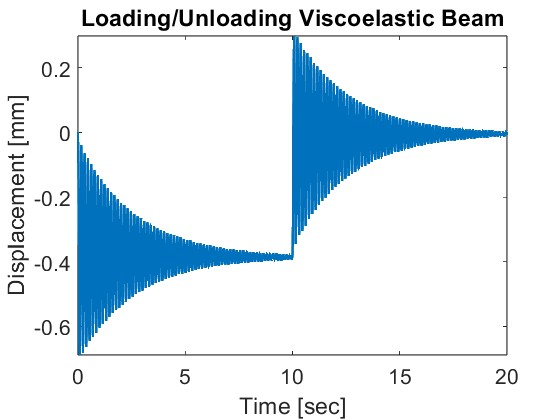}
    \caption{Displacement in vertical direction during loading/unloading.}
    \label{subfig:3-b}
\end{subfigure}
\hfill
\caption{Dynamic FEM calculation of a loaded and unloaded beam.}
\label{fig:beam}
\end{figure}

In our fractional material description (\ref{MatFode1}) the stresses have to be analysed by solving the fractional integral for the time $t_n$. The solutions $t_{n-1}$ have to be stored at the integration points. Here the importance of reducing the number of points for the integration becomes evident. The direct exponential sum approximation was implemented in a MATLAB function and connected to the MATLAB FEM program of \citet{Li2021}. Figure \ref{fig:beam} shows the results for a fixed beam which, after loading by an external bending force at the beam end (right side of Figure \ref{fig:beam}(a)), is unloaded. It is realized that the damping leads to a convergence to a stationary state. The structure is discretized by around 3000 elements and the calculation time for this example took around 90 minutes on a notebook with an AMD Ryzen 7 PRO 7840U CPU clocked at 3.30 GHz running Windows 11 and MATLAB R2023b.

\section{Conclusion}
The promising results lead to the idea to further investigate the Remez algorithm to detect the coefficients for the direct sum-of-exponential method. Another open point is the comparison of the results with those obtained when Prony's method is used in combination with the indirect McLean approach. An extension to other applications involving mathematical models with memory is possible.

\section*{DECLARATION OF GENERATIVE AI AND AI-ASSISTED TECHNOLOGIES IN THE WRITING PROCESS}
During the preparation of this work the authors neither used generative AI nor AI-assisted technologies. 
The authors take full responsibility for the content of the publication.

\bibliography{ifacconf}             

\begin{thebibliography}{13}
\providecommand{\natexlab}[1]{#1}
\providecommand{\url}[1]{\texttt{#1}}
\providecommand{\urlprefix}{URL }
\expandafter\ifx\csname urlstyle\endcsname\relax
  \providecommand{\doi}[1]{doi:\discretionary{}{}{}#1}\else
  \providecommand{\doi}{doi:\discretionary{}{}{}\begingroup
  \urlstyle{rm}\Url}\fi

\bibitem[{Beylkin and Monz{\'{o}}n(2005)}]{beylkin2005approximation}
Beylkin, G. and Monz{\'{o}}n, L. (2005).
\newblock On approximation of functions by exponential sums.
\newblock \emph{Applied and Computational Harmonic Analysis}, 19(1), 17--48.

\bibitem[{Beylkin and Monz{\'o}n(2010)}]{beylkin2010approximation}
Beylkin, G. and Monz{\'o}n, L. (2010).
\newblock Approximation by exponential sums revisited.
\newblock \emph{Applied and Computational Harmonic Analysis}, 28(2), 131--149.
\newblock \doi{10.1016/j.acha.2009.08.011}.

\bibitem[{Braess and Hackbusch(2005)}]{BraessHackbusch2005}
Braess, D. and Hackbusch, W. (2005).
\newblock Approximation of $1/x$ by exponential sums in $[1, \infty)$.
\newblock \emph{IMA Journal of Numerical Analysis}, 25(4), 685--697.
\newblock \doi{10.1093/imanum/dri015}.

\bibitem[{Caputo and Mainardi(1971)}]{Caputo1971}
Caputo, M. and Mainardi, F. (1971).
\newblock A new dissipation model based on memory mechanism.
\newblock \emph{Pure and Applied Geophysics}, 91(1), 134--147.
\newblock \doi{10.1007/BF00879562}.

\bibitem[{Chaudhary et~al.(2025)Chaudhary, Diethelm, Farhadi, and
  Fuchs}]{Chaudhary2025}
Chaudhary, R., Diethelm, K., Farhadi, A., and Fuchs, F.A. (2025).
\newblock An efficient exponential sum approximation of power-law kernels for
  solving fractional differential equation.
\newblock \emph{arXiv}.
\newblock \doi{10.48550/arXiv.2508.20311}.
\newblock ArXiv:2508.20311v1 [math.NA].

\bibitem[{Diethelm(2010)}]{Diethelm2010}
Diethelm, K. (2010).
\newblock \emph{Fractional Differential Equations}.
\newblock Springer, Berlin.

\bibitem[{Diethelm(2023)}]{diethelm2023diffusive}
Diethelm, K. (2023).
\newblock Diffusive representations for the numerical evaluation of fractional
  integrals.
\newblock In \emph{2023 International Conference on Fractional Differentiation
  and Its Applications (ICFDA)}, 1--6. IEEE.

\bibitem[{Gautschi(2020)}]{Gautschi2020}
Gautschi, W. (2020).
\newblock \emph{A Software Repository for Gaussian Quadratures and Christoffel
  Functions}.
\newblock Number~32 in Software, Environments, and Tools. Society for
  Industrial and Applied Mathematics, Philadelphia, PA.
\newblock \doi{10.1137/1.9781611976359}.

\bibitem[{Hackbusch(2019)}]{Hackbusch2019}
Hackbusch, W. (2019).
\newblock Computation of best {$L^\infty$} exponential sums for {$1/x$} by
  {Remez'} algorithm.
\newblock \emph{Computing and Visualization in Science}, 20(1), 1--11.
\newblock \doi{10.1007/s00791-018-00308-4}.

\bibitem[{Levin and Lubinsky(2001)}]{levin2001orthogonal}
Levin, E. and Lubinsky, D.S. (2001).
\newblock \emph{Orthogonal polynomials for exponential weights}, volume~4.
\newblock Springer.

\bibitem[{Li(2021)}]{Li2021}
Li, G. (2021).
\newblock \emph{Introduction to the Finite Element Method and Implementation
  with MATLAB}.
\newblock Cambridge University Press.

\bibitem[{Li(2010)}]{Li2010Fast}
Li, J.R. (2010).
\newblock A fast time stepping method for evaluating fractional integrals.
\newblock \emph{SIAM Journal on Scientific Computing}, 31(6), 4696--4714.
\newblock \doi{10.1137/080736533}.

\bibitem[{McLean(2018)}]{mclean2018exponential}
McLean, W. (2018).
\newblock Exponential sum approximations for $t^{-\beta}$.
\newblock In J.~Dick, F.~Kuo, and H.~Wo\'zniakowski (eds.), \emph{Contemporary
  Computational Mathematics}, 911--930. Springer, Cham.

\end{thebibliography}
                                                   
\end{document}